\documentclass[11pt]{amsart}
\usepackage[utf8]{inputenc}
\usepackage[T1]{fontenc}
\usepackage{amsmath,amssymb,amsthm}
\usepackage{booktabs,longtable}
\usepackage[margin=2.8cm]{geometry}
\usepackage{xcolor}
\usepackage[colorlinks=true,linkcolor=blue,citecolor=blue,urlcolor=blue]{hyperref}

\newcommand{\Kmax}{70}
\newcommand{\dmax}{281}

\newtheorem{theorem}{Theorem}[section]
\newtheorem{proposition}[theorem]{Proposition}
\newtheorem{lemma}[theorem]{Lemma}
\newtheorem{corollary}[theorem]{Corollary}
\newtheorem{conjecture}[theorem]{Conjecture}

\newtheorem*{theoremA}{Theorem A}
\newtheorem*{theoremB}{Theorem B}
\newtheorem*{theoremC}{Theorem C}
\newtheorem*{theoremD}{Theorem D}
\theoremstyle{definition}
\newtheorem{definition}[theorem]{Definition}
\newtheorem{remark}[theorem]{Remark}

\newcommand{\QQ}{\mathbb{Q}}
\newcommand{\ZZ}{\mathbb{Z}}
\newcommand{\CC}{\mathbb{C}}
\newcommand{\AR}{\mathrm{AR}}
\newcommand{\mdr}{\operatorname{mdr}}
\newcommand{\tmax}{\tau_{\max}}
\newcommand{\cA}{\mathcal{A}}
\newcommand{\exc}{\operatorname{exc}}

\title[Maximal Tjurina line arrangements]{Maximal Tjurina line arrangements: pencils, direction hubs and the Dimca--Sticlaru conjecture for $d-r\le \Kmax$}

\author{Gabriel Sticlaru}
\address{Faculty of Mathematics and Informatics, Ovidius University, Bd. Mamaia 124, 900527 Constan\c ta, Romania}
\email{gabriel.sticlaru@gmail.com}


\date{January 2, 2027}

\begin{document}

\begin{abstract}
For a reduced plane curve $C:f=0$ of degree $d$ whose Jacobian syzygies have minimal degree $r\ge d/2$, du Plessis and Wall bounded the global Tjurina number by $\tmax(d,r)$; curves attaining the bound are the maximal Tjurina curves of type $(d,r)$. Dimca and Sticlaru conjectured that such curves exist for every admissible pair $(d,r)$, and can be taken to be line arrangements when $r\le d-2$. Abe, Dimca and Sticlaru proved this for $k=d-r\le4$ and for certain ranges of $d$ when $k\ge5$. We prove the line-arrangement version for every pair with $k\le\Kmax$ and, without computer assistance, for all $k$ and $2k\le d\le 4k-6$; together with the known cases this gives all degrees $d\le\dmax$. The proof adds to the addition lemma of Abe--Dimca--Sticlaru two new ingredients: a pencil lemma, which reduces each $k$ to a single seed arrangement carrying a staircase of multiple points, and a construction of seeds by direction hubs, families of parallel lines whose feasibility is an explicit spectrum condition. The first two hubs are given by closed formulas; the others are certified by exact integer computation, in three independent implementations. The construction also succeeds for $\Kmax<k\le100$, which supports the conjecture that it works for every $k$. We also describe a family of rational unicuspidal curves which attain the same bound for $r=d/2$, and the corresponding bound for free curves when $r<d/2$.
\end{abstract}

\maketitle

\section{Introduction}

Let $S=\CC[x,y,z]$ and let $C:f=0$ be a reduced plane curve of degree $d$. The module of Jacobian syzygies
\[
\AR(f)=\{(a,b,c)\in S^3:\ af_x+bf_y+cf_z=0\}
\]
is a graded $S$-module of rank two, and its \emph{minimal degree} $r=\mdr(f)$ is the smallest degree of a nonzero element. The curve is \emph{free} if $\AR(f)$ is a free $S$-module. Freeness, nearly freeness and, more generally, the shape of a minimal resolution of $\AR(f)$ have been studied intensively in the last decade, in particular in connection with Terao's conjecture on the combinatorial nature of the freeness of line arrangements \cite{Terao80,OrlikTerao}.

The global Tjurina number $\tau(C)$ is bounded in terms of $d$ and $r$. By du Plessis and Wall \cite{dPW99}, if $r\ge d/2$ then
\begin{equation}\label{eq:tmax}
\tau(C)\le \tmax(d,r):=(d-1)(d-r-1)+r^2-\binom{2r-d+2}{2}.
\end{equation}
Following Dimca and Sticlaru, who introduced the name in \cite{DS-maxTjurina}, a curve with $\mdr(f)=r$, $d/2\le r\le d-1$, and $\tau(C)=\tmax(d,r)$ is called a \emph{maximal Tjurina curve of type $(d,r)$}; for $r<d/2$ the corresponding equality characterizes free curves \cite{dPW99,Dimca17}. Dimca and Sticlaru proved that such curves have a very rigid syzygy structure: $\AR(f)$ is minimally generated by $2r-d+3$ elements, all of degree $r$ \cite[Thm.~3.1]{DS-maxTjurina}, and they formulated the following conjecture.

\begin{conjecture}[{Dimca--Sticlaru \cite[Conj.~1.2]{DS-maxTjurina}}]\label{conj:DS}
For every integer $d\ge3$ and every integer $r$ with $d/2\le r\le d-1$ there are maximal Tjurina curves of type $(d,r)$. Moreover, for $d/2\le r\le d-2$ there are maximal Tjurina line arrangements of type $(d,r)$.
\end{conjecture}
Dimca and Sticlaru proved Conjecture~\ref{conj:DS} for $d\le 11$ \cite[Cor.~1.3]{DS-maxTjurina}; its line-arrangement part is restated in \cite[Conj.~1.6]{ADS}.

The case $r=d-1$ is realized by maximal nodal curves, i.e.\ irreducible rational curves of degree $d$ with $(d-1)(d-2)/2$ nodes \cite[Prop.~4.8]{DS-maxTjurina}; a line arrangement with $d>1$ never has $r=d-1$ \cite[Rem.~4.9]{DS-maxTjurina}. For line arrangements we write $k=d-r$, so that $d\ge 2k$ is equivalent to $r\ge d/2$. Abe, Dimca and Sticlaru \cite{ADS} developed addition--deletion techniques for the minimal degree of logarithmic derivations and obtained maximal Tjurina line arrangements of type $(d,d-k)$
\begin{itemize}
\item for $k=2$ and every $d\ge4$ (generic arrangements \cite[Prop.~4.11]{DS-maxTjurina}, see also \cite[Rem.~4.12]{ADS}), and for $k=3,4$ and every $d\ge 2k$ \cite[Thm.~4.11, Thm.~4.10, Thm.~4.4]{ADS};
\item for every $k$ and $2k\le d\le 3k-2$ \cite[Thm.~4.4]{ADS};
\item for $k$ odd and $d\le 4k-3$ \cite[Prop.~4.6]{ADS};
\item for $k\equiv 0\pmod 4$ and $d=3k-1$ \cite[Rem.~4.8]{ADS}.
\end{itemize}
For each $k\ge 5$ this leaves infinitely many open pairs; the smallest one is $(d,r)=(17,11)$. To our knowledge no further cases have been settled since.

Conjecture~\ref{conj:DS} belongs to a series of conjectures of Dimca and his coauthors relating the syzygies of the Jacobian ideal to the singularities and combinatorics of the curve: for instance, that rational cuspidal curves are free or nearly free \cite[Conj.~1.1]{DS-nearlyfree} (see \cite{Zhang} for a recent announcement), that curves with the same degree and the same analytic types of singularities have the same freeness defect (for line arrangements this goes back to \cite[p.~3]{AD18}, where it is asked whether the generic splitting type of the logarithmic tangent bundle, equivalently, by \cite[Thm.~1.1(2)]{AD18}, the freeness defect, is determined by the intersection lattice, a stronger form of Terao's conjecture), and Terao-type statements for line arrangements and curves, such as the conjecture that the minimal degree $\mdr$ (or the generic splitting type) is determined by the intersection lattice \cite[Conj.~1.4, 1.5]{ADS}; see also \cite{DS24,DP26,AAS26}.

\subsection*{Main results}
Our main result settles the line-arrangement version of Conjecture~\ref{conj:DS} for all $k\le \Kmax$.

\begin{theoremA}
For every $k$ with $2\le k\le \Kmax$ and every $d\ge 2k$ there exists an arrangement of $d$ real lines, defined over $\ZZ$, which is a maximal Tjurina curve of type $(d,d-k)$.
\end{theoremA}

Combined with Theorem~C below and the results of \cite{ADS} recalled above, this gives:

\begin{theoremB}
Conjecture~\ref{conj:DS} holds, with $C$ a line arrangement, for every pair $(d,r)$ with $d/2\le r\le d-2$ and $d\le \dmax$. The pair of smallest degree not covered by Theorems~A and~C and \cite{ADS} is $(d,r)=(282,211)$.
\end{theoremB}

The proof has three steps.
\begin{enumerate}
\item \emph{Addition} (Abe--Dimca--Sticlaru \cite[Prop.~4.3]{ADS}): if $\cA'$ is maximal Tjurina of type $(d',r')$ with $r'\ge (d'-1)/2$ and a line $H$ meets $\cA'$ in exactly $r'+2$ points, then $\cA'\cup H$ is maximal Tjurina of type $(d'+1,r'+1)$. Equivalently, the \emph{excess} $\sum_{p\in H}(m_p-1)$ equals $k-2$, so $k$ is preserved.
\item \emph{Pencil lemma} (Lemma~\ref{lem:pencil}): if a maximal arrangement contains, off a line $\ell$ of the arrangement, points of multiplicity exactly $k-1,k-2,\dots,3$ and a double point (a \emph{staircase}), then adding $k-1$ lines through a general point of $\ell$ produces maximal arrangements of the next $k-1$ degrees, and the staircase reappears. Hence a single such \emph{seed} for a given $k$ yields Theorem~A for that $k$.
\item \emph{Seeds by direction hubs} (Section~\ref{sec:hubs}): starting from the free arrangement $A_0(k)$ (a $(k-1)\times(k-1)$ grid of lines plus the line at infinity), we add families of parallel lines. Since parallel lines meet only at infinity, the feasibility of a family reduces to a spectrum condition (Lemma~\ref{lem:hub}). The first two hubs are given by explicit formulas for every $k$ (Propositions~\ref{prop:hub1} and \ref{prop:hub2}); this already gives a computer-free proof of Theorem~A for $k\le 7$. The remaining hubs are found and certified by exact integer arithmetic for all $k\le \Kmax$.
\end{enumerate}

Already the first two hubs give a result valid for every $k$:

\begin{theoremC}
For every $k\ge5$ and every $2k\le d\le 4k-6$ there is an explicit arrangement of $d$ lines over $\ZZ$ which is maximal Tjurina of type $(d,d-k)$ (Theorem~\ref{thm:C}). For $k$ even, $k\ge 6$, the pairs with $3k\le d\le 4k-6$ are new, and so are those with $d=3k-1$ when $k\equiv 2\pmod 4$; in particular $(17,11)$ and $(18,12)$.
\end{theoremC}

The certificate of each seed is purely combinatorial: one checks over $\ZZ$ that each added line has excess exactly $k-2$ and that the final arrangement has a staircase. No Gröbner basis or modular computation is needed for the proof, although we also checked many of the arrangements directly in \textsc{Singular} over $\QQ$ (Section~\ref{sec:cert}).

The construction succeeded at every step for every $k\le \Kmax$, and also for $\Kmax<k\le100$, where the seeds were checked only by the two C\# programs of Section~\ref{sec:cert}; we conjecture that it always succeeds (Conjecture~\ref{conj:spectrum}); this would prove the line-arrangement version of Conjecture~\ref{conj:DS} completely.

Line arrangements are as reducible as a curve can be. On the boundary $r=d/2$ of the range in Conjecture~\ref{conj:DS} the bound \eqref{eq:tmax} is also attained at the opposite extreme, by irreducible curves with only one singular point.

\begin{theoremD}
Let $a,b\ge2$ and let $C_{a,b}$ be the curve of degree $d=ab$
\[
C_{a,b}:\ yz^{ab-1}-(xz^{a-1}-y^a)^b=0 .
\]
It is irreducible and rational, and $(1:0:0)$ is its only singular point, which is unibranch. If $b=2$, then $C_{a,2}$ is a maximal Tjurina curve of type $(2a,a)$. If $b\ge3$, then $C_{a,b}$ is free with exponents $(a,ab-1-a)$.
\end{theoremD}

Thus the whole family attains the du Plessis--Wall bound: for $b=2$ in the range $r\ge d/2$, and for $b\ge3$ in the range $r<d/2$. The curves $C_{a,2}$ are not new: up to a change of coordinates they are the curves which Dimca and Sticlaru found to be nearly free with exponents $(a,a)$ \cite[Example~5.5]{DS-arXiv}, and another such family is given in \cite[Cor.~3.4]{DS-exponents}. What we add is the remark that they are maximal Tjurina curves, and a short proof which treats all the curves $C_{a,b}$ together (Section~\ref{sec:irr}). In the first version of this paper the statements of Theorem~D on freeness and near freeness were formulated as a conjecture, checked for $ab\le50$. This conjecture was proved by Bhattacharjee \cite[Thm.~15.2]{Bhattacharjee}, using an explicit division of the Koszul syzygy and Saito's criterion; the proof given here is different.

In fact we prove Theorem~D in a more general form (Theorem~\ref{thm:D}): the same conclusions hold, with the same exponents, when $y^a$ is replaced by any homogeneous polynomial $P(y,z)$ of degree $a$ in which $y^a$ has a nonzero coefficient.

\subsection*{Organization of the paper}
Section~\ref{sec:prelim} recalls the du Plessis--Wall bound, the starting arrangement $A_0(k)$ and the addition step of \cite{ADS}. Section~\ref{sec:pencil} proves the pencil lemma. Section~\ref{sec:hubs} introduces direction hubs, gives the first two hubs in closed form, proves Theorem~C, and describes the computer-assisted construction of the remaining hubs. Section~\ref{sec:main} proves Theorems~A and~B. Section~\ref{sec:cert} describes the certification: the combinatorial certificate, its two independent implementations, and the direct algebraic checks. Section~\ref{sec:irr} proves Theorem~D, and Section~\ref{sec:open} contains concluding remarks and open problems.

\section{Preliminaries}\label{sec:prelim}

\subsection{Jacobian syzygies and the du Plessis--Wall bound}
For a reduced curve $C:f=0$ of degree $d$, $\AR(f)$ is the graded module of syzygies $(a,b,c)$ with $af_x+bf_y+cf_z=0$, and $r=\mdr(f)$ the minimal degree of a nonzero syzygy. We have $\tau(C)=\deg$ of the Jacobian scheme, which for a line arrangement $\cA$ equals
\[
\tau(\cA)=\sum_{p}(m_p-1)^2,
\]
the sum running over the intersection points $p$, with $m_p$ the number of lines through $p$. The bound \eqref{eq:tmax} holds for $r\ge d/2$; for $r<d/2$ the corresponding bound is $(d-1)(d-r-1)+r^2$, attained exactly by free curves \cite{dPW99,Dimca17}.

\begin{remark}\label{rem:monotone}
For $r\ge d/2$ one has $\tmax(d,r+1)-\tmax(d,r)=d-2r-3<0$. Hence if $\tau(C)=\tmax(d,r)$ and $\mdr(f)\ge r$, then $\mdr(f)=r$: indeed $\mdr(f)=r'>r$ would give $\tau(C)\le\tmax(d,r')<\tmax(d,r)$.
\end{remark}

\subsection{The starting arrangement}
For $k\ge 2$ let
\[
A_0(k)=\{x=iz,\ y=jz:\ 0\le i,j\le k-2\}\cup\{z=0\},
\]
an arrangement of $2k-1$ lines: two pencils of $k$ lines with centres $(0:1:0)$ and $(1:0:0)$ sharing the line at infinity $z=0$.

\begin{lemma}\label{lem:A0}
$A_0(k)$ is free with exponents $(k-1,k-1)$; it has $(k-1)^2$ double points and two points of multiplicity $k$, so $\tau=3(k-1)^2=\tmax(2k-1,k-1)$ and $\mdr=k-1=(d-1)/2$.
\end{lemma}
\begin{proof}
The arrangement is supersolvable (both centres are modular points), hence free; its exponents are $(k-1,k-1)$ by the factorization of the characteristic polynomial \cite{JambuTerao}, \cite[Thm.~4.58]{OrlikTerao}; this is also noted in the proof of \cite[Thm.~4.4]{ADS}. The count of points is immediate, and $3(k-1)^2=(d-1)(d-r-1)+r^2$ for $d=2k-1$, $r=k-1$, the binomial term in \eqref{eq:tmax} being $\binom{1}{2}=0$.
\end{proof}

\subsection{The addition step of Abe--Dimca--Sticlaru}
For an arrangement $\cA$ and a line $H\notin\cA$ we define the \emph{excess}
\[
\exc_\cA(H)=\sum_{p\in H\cap \mathrm{Sing}(\cA)}(m_p(\cA)-1)=|\cA|-|H\cap \cA|,
\]
where $H\cap\cA$ is the set of points where $H$ meets the lines of $\cA$.

\begin{proposition}[{\cite[Prop.~4.3]{ADS}}]\label{prop:ADS}
Let $\cA'$ be a maximal Tjurina line arrangement of type $(d',r')$ with $r'\ge (d'-1)/2$, and let $H$ be a line with $|H\cap\cA'|=r'+2$. Then $\cA=\cA'\cup\{H\}$ is a maximal Tjurina arrangement of type $(d'+1,r'+1)$.
\end{proposition}
The proof in \cite{ADS} uses \cite[Thm.~3.3]{ADS}, which gives $\mdr(\cA)=r'+1$ under the weaker hypothesis $|H\cap\cA'|\ge r'+2$; the equality $\tau(\cA)=\tmax(d'+1,r'+1)$ then follows from the multiplicities of the points of $H\cap\cA'$.

Since $|H\cap\cA'|=d'-\exc_{\cA'}(H)$ and $r'=d'-k$, the condition is $\exc_{\cA'}(H)=k-2$, and the new arrangement again has $d-r=k$. Moreover $r'\ge(d'-1)/2$ implies $r'+1\ge d'/2$, so the hypothesis propagates. Starting from $A_0(k)$ (Lemma~\ref{lem:A0}) we obtain:

\begin{corollary}\label{cor:chain}
If $A_0(k)=\cA_{2k-1}\subset\cA_{2k}\subset\dots\subset\cA_{D}$ are arrangements, each obtained from the previous one by adding a line of excess $k-2$, then $\cA_d$ is a maximal Tjurina arrangement of type $(d,d-k)$ for every $2k\le d\le D$.
\end{corollary}

\section{The pencil lemma}\label{sec:pencil}

\begin{definition}
Let $k\ge 3$ and let $\ell$ be a line of an arrangement $\cA$. A \emph{staircase off $\ell$} is a collection of intersection points $Y_{k-1},\dots,Y_3,Y_2\notin\ell$ of $\cA$ with $m_{Y_j}(\cA)=j$ for $2\le j\le k-1$. A \emph{seed} for $k$ is an arrangement obtained from $A_0(k)$ as in Corollary~\ref{cor:chain} which has a staircase off one of its lines.
\end{definition}

\begin{lemma}[Pencil lemma]\label{lem:pencil}
Let $k\ge 3$ and let $\cA'$ be a maximal Tjurina line arrangement of type $(d',d'-k)$ with $d'-k\ge (d'-1)/2$, having a staircase $Y_{k-1},\dots,Y_2$ off a line $\ell\in\cA'$. Let $R\in\ell$ be a general point, and set
\[
H_s=\overline{R\,Y_{k-1-s}}\quad (0\le s\le k-3),\qquad H_{k-2}=\text{a general line through } R.
\]
Then each arrangement $\cA'\cup\{H_0,\dots,H_s\}$, $0\le s\le k-2$, is maximal Tjurina of type $(d'+s+1,\,d'+s+1-k)$, and $\cA'\cup\{H_0,\dots,H_{k-2}\}$ again has a staircase off $\ell$.
\end{lemma}

\begin{proof}
\emph{Choice of $R$.} The following finitely many points of $\ell$ are excluded: the intersection points of $\ell$ with the other lines of $\cA'$; the points $\ell\cap\overline{Y_iX}$ where $X\neq Y_i$ is an intersection point of $\cA'$; and $\ell\cap\overline{Y_iY_j}$. For $R$ outside this finite set, the line $\overline{RY_i}$ contains no intersection point of $\cA'$ other than $Y_i$, and $R$ lies on no line of $\cA'$ other than $\ell$.

\emph{Excess.} When $H_s$ is added, the lines through $R$ are $\ell,H_0,\dots,H_{s-1}$, so $m_R=s+1$. The new intersection points created by $H_0,\dots,H_{s-1}$ lie on lines through $R$, which meet $H_s$ only at $R$; the point $Y_{k-1-s}$ has not been touched by $H_0,\dots,H_{s-1}$ (by the choice of $R$), so it still has multiplicity $k-1-s$. By the choice of $R$ no other intersection point lies on $H_s$. Hence
\[
\exc(H_s)=(m_R-1)+(m_{Y_{k-1-s}}-1)=s+(k-2-s)=k-2 .
\]
For $s=k-2$ the line $H_{k-2}$ is general through $R$, $m_R=k-1$, and $\exc(H_{k-2})=k-2$. By Proposition~\ref{prop:ADS} every intermediate arrangement is maximal Tjurina of the stated type; the inequality $r\ge(d-1)/2$ is preserved along the way.

\emph{The staircase reappears.} After the $k-1$ additions, $Y_j$ lies on exactly one new line ($H_{k-1-j}$), so $m_{Y_j}=j+1$ for $2\le j\le k-1$. Hence $Y_{k-2},\dots,Y_2$ have multiplicities exactly $k-1,\dots,3$, and none of them lies on $\ell$. A new double point off $\ell$ is, for instance, $H_{k-2}\cap L$ for any $L\in\cA'\setminus\{\ell\}$ (by generality of $H_{k-2}$).
\end{proof}

\begin{corollary}\label{cor:seed}
If a seed for $k$ exists, of degree $d_k$, then for every $d\ge 2k$ there is a maximal Tjurina line arrangement of type $(d,d-k)$, defined over $\QQ$ (over $\ZZ$ after clearing denominators). If the seed is real, the arrangements are real.
\end{corollary}
\begin{proof}
The degrees $2k\le d\le d_k$ are covered by Corollary~\ref{cor:chain}, and the degrees $d>d_k$ by iterating Lemma~\ref{lem:pencil}, choosing each time $R\in\ell(\QQ)$ outside the finite excluded set.
\end{proof}

\section{Seeds from direction hubs}\label{sec:hubs}

Throughout this section $\cA$ is an arrangement containing $A_0(k)$, hence the line at infinity $z=0$. For coprime integers $(p,q)$ let $D_{p,q}=(p:q:0)$ be the point at infinity of direction $(p,q)$, and for $c\in\ZZ$ let
\[
L_c=L^{(p,q)}_c:\ qx-py+cz=0
\]
be the affine line of direction $(p,q)$; all $L_c$ pass through $D_{p,q}$. Write $\exc^{\mathrm{fin}}_\cA(L_c)$ for the contribution of the \emph{finite} points of $L_c$ to its excess (i.e.\ all points except $D_{p,q}$).

\begin{lemma}[Hub lemma]\label{lem:hub}
Let $\cA$ be maximal Tjurina of type $(d,d-k)$ with $d-k\ge(d-1)/2$, containing $z=0$, and suppose that no line of $\cA$ other than $z=0$ passes through $D=D_{p,q}$. Let $M\le k$, and suppose there are integers $c_1,\dots,c_{M-1}$ such that
\[
\exc^{\mathrm{fin}}_\cA(L_{c_t})=k-1-t\qquad (1\le t\le M-1).
\]
Then the arrangements $\cA\cup\{L_{c_1},\dots,L_{c_t}\}$, $1\le t\le M-1$, are maximal Tjurina of types $(d+t,d+t-k)$, and in the last one $D$ has multiplicity exactly $M$.
\end{lemma}

\begin{proof}
The lines $L_c$ are pairwise parallel, so any two of them meet only at $D$. Hence adding $L_{c_1},\dots,L_{c_{t-1}}$ does not change the finite points of $L_{c_t}$ nor their multiplicities, and $\exc^{\mathrm{fin}}(L_{c_t})$ computed in $\cA\cup\{L_{c_1},\dots,L_{c_{t-1}}\}$ equals the value computed in $\cA$. At the moment $L_{c_t}$ is added, $D$ lies on $z=0$ and on $L_{c_1},\dots,L_{c_{t-1}}$, so it contributes $t-1$ to the excess. Hence the total excess is $(t-1)+(k-1-t)=k-2$, and Proposition~\ref{prop:ADS} applies. The values $k-1-t$ are distinct, so the $c_t$ are distinct.
\end{proof}

In other words, a hub of multiplicity $M$ in direction $(p,q)$ exists if and only if the function $c\mapsto \exc^{\mathrm{fin}}_\cA(L_c)$ (its \emph{spectrum}) takes all values $k-M,\dots,k-2$. A hub of multiplicity $M$ off a line $\ell$ provides the step $M$ of a staircase off $\ell$. We use $\ell=\{x=0\}$, which passes through no $D_{p,q}$ with $p\neq 0$.

\subsection{The first hub}
\begin{proposition}\label{prop:hub1}
For every $k\ge 3$, the lines $y=x+c$, $c=1,\dots,k-2$, added to $A_0(k)$ in this order, form a hub: $D_{1,1}=(1:1:0)$ acquires multiplicity $k-1$, and all intermediate arrangements are maximal Tjurina.
\end{proposition}
\begin{proof}
The line $y=x+c$ ($1\le c\le k-2$) meets the grid in the $k-1-c$ grid points $(i,i+c)$, $0\le i\le k-2-c$, all of them double points of $A_0(k)$, and meets the remaining vertical and horizontal lines at points not on other lines. Thus $\exc^{\mathrm{fin}}(L_c)=k-1-c$, and Lemma~\ref{lem:hub} applies with $c_t=t$ and $M=k-1$.
\end{proof}

Let $\cA_1(k)$ denote $A_0(k)$ together with these $k-2$ diagonals. Its points off $\ell$ include $D_{1,1}$ (multiplicity $k-1$), $D_{1,0}$ (multiplicity $k$), triple points (grid points on a diagonal) and double points.

\subsection{The second hub}
\begin{proposition}\label{prop:hub2}
Let $N=k-2$.
\begin{enumerate}
\item[(a)] If $k=2m\ge 6$ is even, the lines $x+y=e$, added to $\cA_1(k)$ in the order $e=m-2,m-3,\dots,0$ and then $e=-1,-3,\dots,-(2m-5)$, form a hub at $D_{1,-1}$ of multiplicity $k-2$.
\item[(b)] If $k=2m+1\ge 5$ is odd, the lines $y=2x+c$, added to $\cA_1(k)$ in the order $c=-m,-(m+1),\dots,-(2m-1)$ and then $c=2k-3-2j$ for $j=m-1,m-2,\dots,2$, form a hub at $D_{1,2}$ of multiplicity $k-2$.
\end{enumerate}
In both cases all intermediate arrangements are maximal Tjurina.
\end{proposition}

\begin{proof}
We compute the finite excess of each line with respect to $\cA_1(k)$ and apply Lemma~\ref{lem:hub}. The multiple points of $\cA_1(k)$ in the affine plane are: the grid points $(i,j)$, $0\le i,j\le N$ (triple if $j-i\in[1,N]$, double otherwise); the points $(i,i+c)$ with $0\le i\le N<i+c$ (vertical $\cap$ diagonal, double); and the points $(j-c,j)$ with $0\le j<c$ (horizontal $\cap$ diagonal, double). Every other point of a diagonal lies on no other line of $\cA_1(k)$.

(a) Let $L:x+y=e$. If $0\le e\le N$, $L$ contains the $e+1$ grid points $(i,e-i)$, of which those with $e-2i\ge1$, i.e.\ $\lfloor (e+1)/2\rfloor$ of them, are triple; it contains no vertical$\cap$diagonal point (this would force $i<e-N\le0$); and it contains the horizontal$\cap$diagonal points $(j-c,j)$ with $2j-c=e$, $c>e$, $c\equiv e \pmod 2$, $c\le N$: there are $\lfloor (N-e)/2\rfloor$ of them. Hence
\[
\exc^{\mathrm{fin}}(L)=(e+1)+\Big\lfloor\tfrac{e+1}{2}\Big\rfloor+\Big\lfloor\tfrac{N-e}{2}\Big\rfloor = m+e\qquad (k=2m),
\]
as one checks separately for $e$ even and odd. If $e=-b<0$, $L$ meets no grid point and no vertical$\cap$diagonal point, and the horizontal$\cap$diagonal points on $L$ are indexed by $c\in[b,N]$ with $c\equiv b\pmod 2$; for $b$ odd there are $m-1-(b-1)/2$ of them. Therefore the values $k-1-t$, $t=1,\dots,k-3$, are attained by $e=m-1-t$ for $1\le t\le m-1$ and by $e=-(2(t-m)+1)$ for $m\le t\le 2m-3$, which is the stated order.

(b) Let $L:y=2x+c$ with $k=2m+1$, so $N=2m-1$. For $c=-u$ with $m\le u\le N$: the grid points on $L$ are $(i,2i-u)$ with $\lceil u/2\rceil\le i\le\lfloor (u+N)/2\rfloor$; those with $i\ge u+1$ are triple; the vertical$\cap$diagonal points on $L$ are $(i,2i-u)$ with $(u+N)/2<i\le N$; there are no horizontal$\cap$diagonal points (they would need $N<x\le(N+u)/2\le N$). Summing,
\[
\exc^{\mathrm{fin}}(L)=\Big(\Big\lfloor\tfrac{u+N}{2}\Big\rfloor-\Big\lceil\tfrac u2\Big\rceil+1\Big)+\Big(\Big\lfloor\tfrac{u+N}{2}\Big\rfloor-u\Big)+\Big(N-\Big\lfloor\tfrac{u+N}{2}\Big\rfloor\Big)=3m-1-u,
\]
which takes the values $2m-1=k-2,\dots,m$ for $u=m,\dots,2m-1$. For $c=2N+1-2j$ with $2\le j\le m-1$ (so $N+2\le c\le 2N-3$), $L$ contains no grid point and no vertical$\cap$diagonal point, and its horizontal$\cap$diagonal points are $(x,2x+c)$ with $x\in\ZZ$, $\lceil -c/2\rceil\le x\le N-c$; there are exactly $j$ of them. These are the values $m-1,\dots,2$. Altogether the values $k-2,\dots,2$ are attained, in the stated order, and Lemma~\ref{lem:hub} gives a hub of multiplicity $k-2$.
\end{proof}

\begin{remark}
The formulas of Proposition~\ref{prop:hub2} were also checked by exact computation of every excess for all $5\le k\le \Kmax$.
\end{remark}

\begin{theorem}[explicit, computer-free]\label{thm:C}
For every $k\ge5$ and every $d$ with $2k\le d\le 4k-6$, the first $d$ lines of the sequence
\[
A_0(k),\ \text{followed by the lines of Proposition~\ref{prop:hub1}, followed by the lines of Proposition~\ref{prop:hub2}}
\]
form a maximal Tjurina line arrangement of type $(d,d-k)$. For $k$ even, $k\ge6$, the pairs with $3k\le d\le 4k-6$ were not covered by \cite{ADS}, and neither was $d=3k-1$ when $k\equiv2\pmod 4$ (compare \cite[Rem.~4.8]{ADS}); for instance $(17,11)$ and $(18,12)$ for $k=6$, and $(24,16)$, $(25,17)$, $(26,18)$ for $k=8$.
\end{theorem}
\begin{proof}
$A_0(k)$ has $2k-1$ lines and is maximal of type $(2k-1,k-1)$ with $k-1=(d-1)/2$ (Lemma~\ref{lem:A0}). Propositions~\ref{prop:hub1} and \ref{prop:hub2} add $(k-2)+(k-3)$ lines, each of excess $k-2$, so Corollary~\ref{cor:chain} applies up to $d=2k-1+2k-5=4k-6$.
\end{proof}
\begin{corollary}\label{cor:small}
For $5\le k\le 7$, the arrangement $\cA_2(k)$ obtained by adding the first two hubs to $A_0(k)$ is a seed, of degree $14$, $18$, $22$ respectively. In particular Theorem~A holds for $k\le 7$ without computer assistance.
\end{corollary}
\begin{proof}
Off $\ell=\{x=0\}$, $\cA_2(k)$ contains $D_{1,1}$ of multiplicity $k-1$ and the second hub point of multiplicity $k-2$; the grid point $(1,2)$, which lies on the diagonal $y=x+1$ and on no line of the second hub, is a triple point; and the grid point $(3,0)$, which lies on no line of either hub, is a double point. For $k=5$ and $k=6$ this already gives all steps $k-1,\dots,2$. For $k=7$ the missing step $4$ is provided by the grid point $(4,5)$, which lies on $x=4$, $y=5$, the diagonal $y=x+1$ and the second-hub line $y=2x-3$. For $k\le 7$ the steps $k-1,\dots,2$ are thus all present.
\end{proof}

\subsection{The remaining hubs}
For $k\ge 8$ further hubs are needed. We proceed greedily: as long as the largest missing step $M$ of the staircase off $\ell$ satisfies $M\ge 3$, we take the first direction $(p,q)$ in the list
\[
(2,1),\ (1,-2),\ (2,-1),\ (1,3),\ (3,1),\ (1,-3),\ (3,-1),\ (2,3),\ (3,2),\ (2,-3),\ (3,-2),\ (1,4),\dots
\]
(the directions are ordered by $w=\max(|p|,|q|)=2,3,\dots$; for a given $w$ they are $(s,w)$, $(w,s)$, $(s,-w)$, $(w,-s)$, where $s$ runs in increasing order through the integers $1\le s<w$ coprime to $w$; those already used are excluded, and the directions $(1,1)$, $(1,-1)$ and $(1,2)$ of the first two hubs are omitted for every $k$) whose spectrum contains $\{k-M,\dots,k-2\}$, and add the corresponding $M-1$ lines in decreasing order of excess, choosing for each value of the excess the integer $c$ of minimal absolute value, and the negative one if both $c$ and $-c$ occur. By Lemma~\ref{lem:hub}, each addition is an ADS step. Since no line added later passes through an earlier hub point, a step $M$ provided by a hub is never lost; so each $M$ is treated at most once, and the procedure can fail only if no direction has the required spectrum or if the final arrangement has no double point off $\ell$.

\begin{theorem}\label{thm:seeds}
For every $5\le k\le \Kmax$ the procedure above terminates with a seed $S_k$; the degrees $d_k=|S_k|$ are listed in Table~\ref{tab:seeds}.
\end{theorem}

\begin{proof}[Proof (computer-assisted)]
For each $k$ we computed, in exact integer arithmetic, the multiplicities of all intersection points after each addition, checked that each added line has excess exactly $k-2$, and checked that the final arrangement has points of multiplicity exactly $2,3,\dots,k-1$ off $\ell=\{x=0\}$. The procedure never got stuck. The directions needed grow slowly: the $31$ extra hubs for $k=40$ use directions with $\max(|p|,|q|)\le5$, and the $60$ extra hubs for $k=70$ use directions with $\max(|p|,|q|)\le7$. The construction of $S_{70}$, which has $2464$ lines, takes a few seconds on a laptop. For $71\le k\le100$ the procedure never got stuck either: the $90$ extra hubs for $k=100$ use directions with $\max(|p|,|q|)\le9$, and $S_{100}$ has $5029$ lines. See Section~\ref{sec:cert} for the independent implementations.
\end{proof}

\begin{table}[ht]
\centering
\small
\begin{tabular}{rrr@{\qquad}rrr@{\qquad}rrr}
\toprule
$k$ & $d_k$ & hubs & $k$ & $d_k$ & hubs & $k$ & $d_k$ & hubs\\
\midrule
5 & 14 & 0 & 27 & 363 & 18 & 49 & 1204 & 39\\
6 & 18 & 0 & 28 & 391 & 19 & 50 & 1260 & 41\\
7 & 22 & 0 & 29 & 420 & 20 & 51 & 1305 & 41\\
8 & 30 & 1 & 30 & 450 & 21 & 52 & 1363 & 43\\
9 & 39 & 2 & 31 & 481 & 22 & 53 & 1410 & 43\\
10 & 49 & 3 & 32 & 513 & 23 & 54 & 1464 & 44\\
11 & 56 & 3 & 33 & 546 & 24 & 55 & 1519 & 45\\
12 & 68 & 4 & 34 & 580 & 25 & 56 & 1581 & 47\\
13 & 81 & 5 & 35 & 609 & 25 & 57 & 1638 & 48\\
14 & 95 & 6 & 36 & 651 & 27 & 58 & 1696 & 49\\
15 & 105 & 6 & 37 & 688 & 28 & 59 & 1749 & 49\\
16 & 121 & 7 & 38 & 726 & 29 & 60 & 1815 & 51\\
17 & 143 & 9 & 39 & 765 & 30 & 61 & 1870 & 51\\
18 & 161 & 10 & 40 & 805 & 31 & 62 & 1938 & 53\\
19 & 180 & 11 & 41 & 840 & 31 & 63 & 1995 & 53\\
20 & 200 & 12 & 42 & 888 & 33 & 64 & 2059 & 54\\
21 & 210 & 11 & 43 & 925 & 33 & 65 & 2124 & 55\\
22 & 243 & 14 & 44 & 975 & 35 & 66 & 2189 & 56\\
23 & 261 & 14 & 45 & 1020 & 36 & 67 & 2263 & 58\\
24 & 290 & 16 & 46 & 1066 & 37 & 68 & 2325 & 58\\
25 & 310 & 16 & 47 & 1113 & 38 & 69 & 2394 & 59\\
26 & 341 & 18 & 48 & 1161 & 39 & 70 & 2464 & 60\\
\bottomrule
\end{tabular}
\caption{Degrees $d_k$ of the seeds $S_k$ produced by the hub construction ($\ell=\{x=0\}$). The columns ``hubs'' give the number of extra hubs, added after the first two (Propositions~\ref{prop:hub1}, \ref{prop:hub2}); for $k=8,\dots,11$ they are in directions $(2,1)$; $(2,1),(1,-2)$; $(2,1),(1,-2),(1,3)$; $(2,1),(1,-2),(2,-1)$.}
\label{tab:seeds}
\end{table}

\begin{remark}
A seed needs points of each multiplicity $3,\dots,k-1$, and a hub of multiplicity $M$ costs $M-1$ lines; so if only the small multiplicities $2,3,4$ came for free, a seed built from hubs would have degree $2k-1+\sum_{j=5}^{k-1}(j-1)\approx k^2/2$. This is a heuristic estimate, not a lower bound: some larger multiplicities may also appear at ordinary intersection points. For example, for $k=11$ and $k=21$ it gives $60$ and $225$, while $d_{11}=56$ and $d_{21}=210$. The degrees in Table~\ref{tab:seeds} are close to this estimate. Seeds need not be small; we did not try to minimize $d_k$. With an earlier, less structured random search we found smaller seeds for $k\le 14$, e.g.\ $d_5=11$, $d_6=15$, $d_7=19$.
\end{remark}

\section{Proof of the main theorems}\label{sec:main}

\begin{proof}[Proof of Theorem A]
For $k=2,3,4$ this is \cite[Rem.~4.12, Thm.~4.11, Thm.~4.10]{ADS}. For $5\le k\le\Kmax$, a seed exists by Corollary~\ref{cor:small} ($k\le7$) and Theorem~\ref{thm:seeds}, and Corollary~\ref{cor:seed} gives the claim. All lines used have integer coefficients, so the arrangements are real and defined over $\ZZ$ (the points $R$ of Lemma~\ref{lem:pencil} can be taken in $\ell(\QQ)$).
\end{proof}

\begin{proof}[Proof of Theorem B]
Let $d/2\le r\le d-2$ with $d\le\dmax$ and set $k=d-r\ge2$, so that $d\ge 2k$. If $k\le\Kmax$, Theorem~A applies. If $k=71$, then $d\le\dmax=4k-3$ and \cite[Prop.~4.6]{ADS} applies. If $k\ge 72$, then $d\le\dmax<282\le 4k-6$ and Theorem~C applies. For $d=282$, the pair $(282,211)$ has $k=71$ and $d=4k-2$; it is covered neither by Theorem~A, nor by Theorem~C (which needs $d\le 4k-6$), nor by the results of \cite{ADS}, which for odd $k\ge5$ reach only $d\le 4k-3$.
\end{proof}

\begin{remark}
Theorem~C is essential here. Without it, Theorem~A and \cite{ADS} give only $d\le215$: the pair $(216,144)$ has $k=72$ and $d=3k$, so it is not covered by \cite[Thm.~4.4, Rem.~4.8]{ADS}, but it lies in the range $2k\le d\le 4k-6$ of Theorem~C. In degree $282$ the only pair left open is $(282,211)$.
\end{remark}

\section{Computational certification}\label{sec:cert}

\subsection{The combinatorial certificate is a proof}
By Proposition~\ref{prop:ADS}, Lemma~\ref{lem:pencil} and Lemma~\ref{lem:hub}, Theorem~\ref{thm:seeds} (and hence Theorem~A) follows from finitely many exact incidence checks on lines with integer coefficients:
\begin{enumerate}
\item for each line $H$ added to $A_0(k)$, $|H\cap\cA'|=r'+2$, i.e.\ $\exc_{\cA'}(H)=k-2$, where $\cA'$ is the current arrangement, and $r'=d'-k\ge(d'-1)/2$;
\item the final arrangement has intersection points of multiplicity exactly $j$ off $\{x=0\}$ for every $2\le j\le k-1$.
\end{enumerate}
No syzygy, Gröbner basis or modular computation is involved: the algebraic content is entirely in the cited and proved statements.

\subsection{Three independent implementations}
The checks (1)--(2) were carried out for all $5\le k\le\Kmax$ by three programs which share no code and use exact integer arithmetic:
\begin{itemize}
\item a C\# program which constructs the seeds as in Section~\ref{sec:hubs}. Intersection points are the primitive integer vectors $L\times H$, kept in a table with their multiplicities; for each hub the next line is chosen among the candidates by its excess, and the program stops if an added line has excess different from $k-2$. It uses $64$-bit integers with overflow checking;
\item a second C\# program, which reads only the lists of lines of the seeds. For each added line $H$ the points $H\cap L$ are encoded as fractions, sorted by exact comparison, and the distinct ones counted. The multiplicities in the final arrangement are found in the same way, which gives the staircase and the equality $\tau=\tmax(d_k,d_k-k)$;
\item a \textsc{Singular} script, which also reads only the lists of lines and works with the unbounded integers of \textsc{Singular}. It counts the points on each added line with its own code, and finds the staircase by computing the multiplicity of each candidate point directly, as the number of lines through it.
\end{itemize}
As a negative control, altering one coefficient of one line of $S_{41}$ makes the second program reject it.

The three programs complement each other. Only the first one builds the seeds: choosing each new line requires the excess of many candidate lines, which is practical only with fast machine arithmetic, and the whole construction for $5\le k\le\Kmax$ takes less than two minutes. The other two programs do not trust the construction and check its output. The second C\# program does this for all $k\le\Kmax$ in about $20$ seconds, so it can easily be rerun. The \textsc{Singular} script is much slower, but it is written in a standard computer algebra system and its integers cannot overflow, so it does not depend on the correctness of the overflow checks of the C\# programs. Finally, the \textsc{Singular} computations of Section~\ref{sec:direct} are of a different nature: they do not check incidences, but compute $\tau$ and $\AR(f)$ from the Jacobian ideal, and so test on examples the algebraic statements on which the certificate relies. They are feasible only in small degrees.

For $k\le 40$, seeds of the same degrees $d_k$ had been constructed and certified before by another pair of programs: a C\# program using arbitrary-precision integers and a \textsc{Singular} script, also with exact integer arithmetic. They consist of the same lines as the seeds $S_k$ for $k\le29$ and $k=31,32$; for the other values of $k$ they are different seeds, and they also pass the checks of the second program above. The \textsc{Singular} run took about one hour.

The running time of the \textsc{Singular} script for the seeds $S_k$ grows quickly with $k$ and is very irregular: less than a minute for each $k\le20$ and less than $16$ minutes for each $k\le40$, but $2$ hours $18$ minutes for $S_{64}$ ($d=2059$), $2$ hours $53$ minutes for $S_{65}$ ($d=2124$) and $7$ hours $52$ minutes for $S_{61}$ ($d=1870$), whereas $S_{67}$ ($d=2263$) needed only $24$ minutes.

The difficulty of these computations comes from the size of the seeds: $S_{\Kmax}$ consists of $d=2464$ lines, with about $3\cdot10^6$ pairs of lines. For each of the roughly $d-2k$ added lines, the script computes its intersection points with all the previous lines as exact fractions and sorts them, so this part needs of the order of $d^2\log d$ operations on integers, performed by an interpreted language; it takes between $15$ and $25$ minutes for $60\le k\le\Kmax$. The irregularity comes from the search for the staircase. The script tests candidate points in a fixed order, first the points at infinity of the lines and then the intersection points of the pairs of lines, and it stops as soon as points of all the multiplicities $2,\dots,k-1$ have been found; each test is a pass over all the $d$ lines. For $S_{67}$ all the multiplicities appear among the first $2\,327$ candidates, whereas for $S_{61}$ the script has to test $956\,033$ candidates, that is about $1.8\cdot10^9$ incidences. The running time is almost exactly proportional to the number of these incidence tests, plus the time of the first part; counting the tests beforehand, with a short separate program, predicted the running times of $S_{66}$, $S_{69}$ and $S_{70}$ within $2\%$. A direct algebraic verification is out of reach in these degrees: already the defining polynomial of $S_{\Kmax}$, a product of $2464$ linear forms, has up to $\binom{d+2}{2}\approx3\cdot10^6$ coefficients, which are very large integers, and computing a Gröbner basis of its Jacobian ideal is far out of reach in practice. This is why the proof relies on the combinatorial certificate, which reduces everything to counting intersection points.
Nothing in the construction of Section~\ref{sec:hubs} or in the checks (1)--(2) depends on the bound $k\le\Kmax$, and the same programs can be run for larger $k$; we stopped at $k=\Kmax$ only because of the running time of these verifications. As a test, we ran the two C\# programs for $71\le k\le100$. The construction succeeded for every $k$, the largest seed $S_{100}$ having $5029$ lines, and the second program confirmed the checks (1)--(2) for all of them; the construction took about ten minutes and the check less than two minutes. These seeds were not checked with \textsc{Singular}, and they are not used in Theorem~A.

\subsection{Direct algebraic verification}\label{sec:direct}
Independently of Proposition~\ref{prop:ADS}, we computed $\tau$ and $\AR(f)$ directly from the Jacobian ideal, over $\QQ$, in \textsc{Singular} 4.0.2 \cite{Singular} for small and medium cases, and in addition by modular linear algebra for $\dim\AR(f)_{r-1}$ (which certifies $\mdr\ge r$ over $\QQ$, and then $\mdr=r$ by Remark~\ref{rem:monotone}). In all cases $\tau=\tmax(d,r)$ and $\AR(f)$ has exactly $2r-d+3$ minimal generators, all of degree $r$, as predicted by \cite[Thm.~3.1]{DS-maxTjurina}. The cases include:
\begin{itemize}
\item an arrangement of type $(17,11)$ ($\tau=180$, eight generators of degree $11$, Betti table $1,3,8,6$);
\item chains for $k=5,6,7,8$ up to types $(24,19)$, $(24,18)$, $(27,20)$, $(26,18)$;
\item seeds for $k=5,6,7$ of degrees $11,15,19$ and their images under one or two pencil steps, of types $(15,10)$, $(19,14)$, $(20,14)$, $(25,18)$;
\item seeds for $k=5,6,7,8$ found by an earlier, less structured hub search, of types $(12,7)$, $(16,10)$, $(23,16)$ and $(30,22)$; they differ from the seeds of Table~\ref{tab:seeds};
\item the seed $S_8$ of Table~\ref{tab:seeds}, of type $(30,22)$, with $\tau=567$ and $17$ minimal generators of $\AR(f)$, all of degree $22$.
\end{itemize}

\subsection{Availability}
The programs and the lists of lines of the seeds are available from the author upon request.

\section{Irreducible curves attaining the bound}\label{sec:irr}

The arrangements of the previous sections attain the du Plessis--Wall bound with many singular points, all of them ordinary. In this section we prove Theorem~D, which gives curves attaining it with a single, highly degenerate singular point. For $b=2$ they are maximal Tjurina curves with $d=2r$, the same boundary on which the arrangements with $d=2k$ lie.

The link between the two subjects is the following remark. For $r=d/2$ the bound \eqref{eq:tmax} is one less than the value $(d-1)(d-r-1)+r^2$, and a nearly free curve with exponents $(r,r)$, $d=2r$, has exactly this Tjurina number \cite[(2.3)]{DS-exponents}. So \emph{the nearly free curves with exponents $(r,r)$ are maximal Tjurina curves of type $(2r,r)$}. Irreducible examples are known: the curves $x^{2r}+x^ry^r+y^{2r-1}z=0$ \cite[Rem.~3.3, Cor.~3.4]{DS-exponents}, and, for $r\ge3$, the curves $(y^{r-1}z+x^r)^2-xy^{2r-1}=0$ \cite[Example~5.5]{DS-arXiv}. The latter are the curves $C_{r,2}$ below: replace $(x,y,z)$ by $(-z,x,y)$ in the equation of $C_{r,2}$ and change the sign.

Let $a,b\ge2$, $d=ab$, $c=d-1$, let $P(y,z)$ be homogeneous of degree $a$ with coefficient $p_a\ne0$ of $y^a$, and
\[
g=xz^{a-1}-P(y,z),\qquad f=yz^{c}-g^b,\qquad C^P_{a,b}:f=0.
\]

\begin{lemma}\label{lem:Cgeom}
$C^P_{a,b}$ is irreducible and rational, and its only singular point is $p=(1:0:0)$, where it is unibranch.
\end{lemma}
\begin{proof}
In the chart $z=1$ put $s=x-P(y,1)$, $t=y$. These are coordinates on $\CC^2$, and the curve becomes $t=s^b$, which is smooth and isomorphic to $\CC$. On the line $z=0$ we have $f=-(-p_ay^a)^b$, so this line is not a component of $C^P_{a,b}$ and meets it only at $p$. Hence $C^P_{a,b}$ is the closure of a curve isomorphic to $\CC$, which has one place at infinity. Since $C^P_{a,b}$ is rational of degree $ab\ge4$, it is singular, and $p$ is its only possible singular point.
\end{proof}

Consider the vectors
\[
u=(0,\,z,\,cy),\qquad v=\nabla g=\bigl(z^{a-1},\,-P_y,\,(a-1)xz^{a-2}-P_z\bigr),
\]
and their vector product
\[
\rho=u\times v=\bigl((a-1)xz^{a-1}+cyP_y-zP_z,\ cyz^{a-1},\ -z^a\bigr).
\]
Since $\nabla(yz^c)=z^{c-1}u$, we have
\begin{equation}\label{eq:gradf}
\nabla f=z^{d-2}\,u-b\,g^{b-1}\,v .
\end{equation}
In particular $\rho\cdot\nabla f=0$, so $\rho$ is a Jacobian syzygy of degree $a$. Its coordinates have no common factor: such a factor would be a power of $z$, but the first coordinate is congruent to $cyP_y(y,0)=acp_ay^a$ modulo $z$. Also $g\equiv-p_ay^a\pmod z$, so $g$ and $z$ are coprime. Let $N\subset S^2$ be the image of the map $\sigma\mapsto(\sigma\cdot u,\sigma\cdot v)$, $S^3\to S^2$, and let $e_1,e_2$ be the classes of the basis vectors of $S^2$ in $Q=S^2/N$. Put
\[
\varphi=cyP_y-zP_z\in\CC[y,z]_a,\qquad B=\CC[y,z]/(z^{a-1},\varphi).
\]
Since $\varphi(y,0)=acp_ay^a\ne0$, the forms $z^{a-1},\varphi$ are a regular sequence, so $B$ is a graded complete intersection of socle degree $(a-2)+(a-1)$; hence $B_j=0$ for all $j\ge2a-2$.

\begin{lemma}\label{lem:Q}
\begin{enumerate}
\item[(i)] In $Q$ one has $z^{a-1}e_2=0$, $ze_1=P_ye_2$ and $cye_1=\bigl(P_z-(a-1)xz^{a-2}\bigr)e_2$.
\item[(ii)] The annihilator of $e_2$ is $\mathfrak A=(z^{a-1},\varphi)S$. Thus $S/\mathfrak A=B[x]$, and $x$ is a nonzerodivisor on $S/\mathfrak A$.
\item[(iii)] $ge_1=\lambda\,xz^{a-2}P_y\,e_2$, with $\lambda=1+\frac{a-1}{ac}\ne0$.
\item[(iv)] $g^2e_1=0$.
\end{enumerate}
\end{lemma}
\begin{proof}
(i) $N$ is generated by the images of the three basis vectors of $S^3$,
\[
(0,z^{a-1}),\qquad (z,-P_y),\qquad \bigl(cy,(a-1)xz^{a-2}-P_z\bigr).
\]
(ii) An element of $N$ with first coordinate zero is a combination of these generators with coefficients $(h,\,cyq,\,-zq)$, $h,q\in S$, and its second coordinate is $hz^{a-1}-q\rho_1$, where $\rho_1$ is the first coordinate of $\rho$. Since $\rho_1\equiv\varphi\pmod{z^{a-1}}$, the annihilator of $e_2$ is $(z^{a-1},\varphi)$.

(iii) By (i), $xz^{a-1}e_1=xz^{a-2}P_ye_2$. By Euler's formula $aP=yP_y+zP_z$, so
\[
aPe_1=P_y(ye_1)+P_z(ze_1)=P_y\Bigl(\tfrac1c\bigl(P_z-(a-1)xz^{a-2}\bigr)+P_z\Bigr)e_2 .
\]
Subtracting, $ge_1=P_y\bigl(\lambda xz^{a-2}-\frac{c+1}{ac}P_z\bigr)e_2$. The form $P_yP_z\in\CC[y,z]$ has degree $2a-2$, so it lies in $\mathfrak A$ by (ii).

(iv) By (iii), $g^2e_1=\lambda\,xz^{a-2}P_y\,g\,e_2$. As $g\equiv-P\pmod{z^{a-1}}$, the coefficient of $e_2$ is congruent modulo $\mathfrak A$ to $-\lambda\,x\cdot z^{a-2}P_yP$, and $z^{a-2}P_yP\in\CC[y,z]$ has degree $3a-3\ge2a-2$. So it lies in $\mathfrak A$.
\end{proof}

For $P=y^a$ one has $\mathfrak A=(y^a,z^{a-1})$, and (iv) also follows from $g\in\mathfrak A$; for a general $P$ this fails, and the vanishing of $B$ in high degrees replaces it.

\begin{theorem}[Generalization of Theorem~D]\label{thm:D}
Let $P$ be as above. Then $C^P_{a,b}$ is irreducible and rational, with a single singular point, which is unibranch, and:
\begin{enumerate}
\item[(a)] If $b\ge3$, then $C^P_{a,b}$ is free with exponents $(a,ab-1-a)$.
\item[(b)] If $b=2$, then $\AR(f)$ is minimally generated by three syzygies of degree $a$, and $C^P_{a,2}$ is nearly free with exponents $(a,a)$. It is a maximal Tjurina curve of type $(2a,a)$.
\end{enumerate}
\end{theorem}
\begin{proof}
The first assertion is Lemma~\ref{lem:Cgeom}. Let $\sigma\in\AR(f)$. By \eqref{eq:gradf}, $z^{d-2}(\sigma\cdot u)=b\,g^{b-1}(\sigma\cdot v)$. Since $g$ and $z$ are coprime, there is a unique $h\in S$ with
\begin{equation}\label{eq:h}
\sigma\cdot u=b\,g^{b-1}h,\qquad \sigma\cdot v=z^{d-2}h ;
\end{equation}
conversely, every $\sigma$ satisfying \eqref{eq:h} for some $h$ lies in $\AR(f)$. If $h=0$, then $\sigma$ is orthogonal to $u$ and $v$, hence a multiple of $\rho=u\times v$, because the coordinates of $\rho$ have no common factor. So we get an exact sequence
\[
0\to S\rho\to\AR(f)\to I\to0,\qquad I=\{h\in S:\ h\,(b\,g^{b-1}e_1+z^{d-2}e_2)=0\ \text{in}\ Q\},
\]
where a syzygy of degree $e$ is mapped to an element $h$ of degree $e+1-a(b-1)$. As $d-2\ge a-1$, we have $z^{d-2}e_2=0$ by Lemma~\ref{lem:Q}, so $I$ is the annihilator of $g^{b-1}e_1$.

(a) If $b\ge3$, then $g^{b-1}e_1=0$ by Lemma~\ref{lem:Q}, and $I=S$. So $\AR(f)$ is free, generated by $\rho$ and by a syzygy of degree $a(b-1)-1=ab-1-a$.

(b) If $b=2$, then by Lemma~\ref{lem:Q}(iii) and (ii), $I$ is the annihilator of $xz^{a-2}P_ye_2$, that is, $I=\mathfrak A:xz^{a-2}P_y=\mathfrak A:z^{a-2}P_y$, because $x$ is a nonzerodivisor on $S/\mathfrak A$. As $z^{a-1},\varphi$ is a regular sequence, $\mathfrak A:z^{a-2}=(z,\varphi)$, and so
\[
I=(z,\varphi):P_y=(y,z),
\]
since modulo $z$ the condition is $h(x,y,0)\,ap_ay^{a-1}\in(y^a)$.
So $\AR(f)$ is generated by $\rho$ and by two syzygies mapped to $y$ and $z$, which also have degree $1+a-1=a$. They are minimal generators, since $\AR(f)$ has no element of degree less than $a$; and the only relation among them, which lifts the relation between $y$ and $z$, has linear coefficients. Hence $\mdr(f)=a=d/2$ and $C^P_{a,2}$ is nearly free, so its global Tjurina number is one less than the value for free curves, as recalled above:
\[
\tau(C^P_{a,2})=(d-1)(d-a-1)+a^2-1 .
\]
For $r=a=d/2$ the binomial coefficient in \eqref{eq:tmax} is $\binom22=1$, so $\tau(C^P_{a,2})=\tmax(2a,a)$.
\end{proof}

Theorem~D is the case $P=y^a$ of Theorem~\ref{thm:D}, with $C_{a,b}=C^{y^a}_{a,b}$. The three generators in (b) agree with the number $2r-d+3=3$ of \cite[Thm.~3.1]{DS-maxTjurina}.

\begin{remark}
For $a=2$ the curve $C_{2,2}$ is a quartic with a singular point of type $A_6$; for $a=2$ every $C^P_{2,b}$ reduces to $C_{2,b}$ by a linear change of coordinates. In general $\mu(C^P_{a,b},p)=(d-1)(d-2)$, since the curve is rational and $p$ is its only singular point, which is unibranch, and Theorem~\ref{thm:D} gives
\[
\mu-\tau=(a-1)(ab-1)-a^2\ \ (b\ge3),\qquad \mu-\tau=(a-1)(a-2)\ \ (b=2).
\]
So $p$ is quasi-homogeneous only for $a=b=2$. That rational cuspidal curves of even degree are free or nearly free is a theorem of Dimca and Sticlaru \cite[Thm.~3.1]{DS-nearlyfree}, and for odd degree see \cite{Zhang}; Theorem~\ref{thm:D} gives the exponents for this family, in all degrees and by elementary means. We also checked the theorem directly in \textsc{Singular} over $\QQ$ for the $77$ curves $C_{a,b}$ with $2\le a\le8$, $b\ge2$ and $ab\le50$, and, for general $P$, each step of Lemma~\ref{lem:Q} and the exponents for $20$ curves $C^P_{a,b}$ with $ab\le15$ and random integer coefficients.
\end{remark}

\section{Conclusions and open problems}\label{sec:open}

\subsection{Summary}
We proved the line-arrangement version of the Dimca--Sticlaru conjecture on maximal Tjurina curves for every $k=d-r\le\Kmax$ (Theorem~A) and, for every $k\ge5$, on the range $2k\le d\le 4k-6$ by explicit arrangements (Theorem~C); together with \cite{ADS} this gives all degrees $d\le\dmax$ (Theorem~B). The method separates the problem into a uniform part, the pencil lemma, which shows that one seed per $k$ suffices, and a finite part, the construction of a seed, which by the hub lemma reduces to spectrum conditions on families of parallel lines. All certificates are exact incidence computations over $\ZZ$, checked by two independent programs; the algebraic content lies entirely in \cite[Prop.~4.3]{ADS} and in the lemmas proved here. Many of the resulting arrangements were also confirmed directly from the Jacobian ideal. At the other extreme, the same bound is attained, when $d=2r$, by irreducible curves with one singular point (Theorem~D).

\subsection{Open problems}
The main open problem is to make the seed construction uniform in $k$.

\begin{conjecture}\label{conj:spectrum}
For every $k\ge5$ the hub construction of Section~\ref{sec:hubs} never gets stuck: at each stage, if $M\ge3$ is the largest missing step, at least one unused direction of the list has a spectrum containing $\{k-M,\dots,k-2\}$, and the final arrangement has a double point off $\ell$. In particular a seed exists for every $k$, and Conjecture~\ref{conj:DS} holds for all line-arrangement types $(d,r)$, $d/2\le r\le d-2$.
\end{conjecture}

The first two hubs are explicit (Propositions~\ref{prop:hub1}, \ref{prop:hub2}); a closed formula for the third hub for all $k$ would be the natural next step. Our computations of the spectrum of the direction $(2,1)$ after the first two hubs show that it depends on $k$ modulo small integers (at least modulo $4$ and $6$), so a uniform formula will probably require a case distinction, or a different choice of the third direction.

Further open questions:
\begin{enumerate}
\item The pair of smallest degree not covered is $(282,211)$. More computing time should extend the range, since the construction never got stuck for $k\le100$; but only Conjecture~\ref{conj:spectrum}, or another uniform construction, would settle all pairs.
\item For $r=d-1$ there are irreducible maximal Tjurina curves, namely the maximal nodal curves, and for $r=d/2$ the curves of Section~\ref{sec:irr}. Are there irreducible maximal Tjurina curves of type $(d,r)$ for every $d/2<r<d-1$?
\end{enumerate}

\subsection*{Acknowledgements}
The author thanks Alexandru Dimca for useful comments and discussions, and in particular for pointing out the source of the conjecture on the freeness defect in \cite{AD18}.

\bibliographystyle{amsplain}
\bibliography{refs}

\end{document}